\documentclass[11pt,reqno,a4paper]{amsart}
\usepackage[T1]{fontenc}
\usepackage{lmodern}
\usepackage[a4paper,textwidth=154mm,textheight=240mm,centering,headsep=6mm]{geometry}
\usepackage{amsmath,amssymb,mathtools}
\usepackage[expansion=false]{microtype}
\usepackage{xcolor}
\definecolor{inkblue}{RGB}{24,61,102}
\usepackage[colorlinks=true,linkcolor=inkblue,citecolor=inkblue,
 urlcolor=inkblue,bookmarksnumbered=true,pdfdisplaydoctitle=true,
 pdftitle={Berger's volume conjectures},pdfauthor={Ronggang Li},
 pdfkeywords={Injectivity radius, volume comparison, hemisphere rigidity, geodesic chords}]{hyperref}
\newtheorem*{conjecture}{Conjecture}
\newtheorem{mainthm}{Theorem}

\newtheorem{prop}{Proposition}[section]
\newtheorem{lemma}[prop]{Lemma}
\makeatletter
\renewenvironment{proof}[1][\proofname]{%
  \par\pushQED{\qed}\normalfont
  \topsep6\p@\@plus2\p@\relax
  \trivlist
  \item[\hskip\labelsep\normalfont\bfseries #1\@addpunct{.}]\ignorespaces
}{%
  \popQED\endtrivlist\@endpefalse
}
\makeatother
\theoremstyle{definition}
\newtheorem*{definition}{Definition}
\theoremstyle{remark}
\newtheorem*{remark}{Remark}
\theoremstyle{plain}
\DeclareMathOperator{\Hess}{Hess}
\DeclareMathOperator{\vol}{Vol}
\DeclareMathOperator{\inj}{inj}
\newcommand{\dd}{\,\mathrm d}
\newcommand{\Sph}{\mathbb S}
\newcommand{\arx}[1]{\href{https://arxiv.org/abs/#1}{arXiv:#1}}
\newcommand{\doi}[1]{\href{https://doi.org/#1}{doi:#1}}
\allowdisplaybreaks[1]
\title{Berger's volume conjectures}
\author{Ronggang Li}
\address{School of Mathematics and Statistics, Nanjing University of Information Science and Technology, Nanjing 210044, China}
\email{lrg@pku.edu.cn}
\date{}

\everymath{\displaystyle}

\begin{document}
\begin{abstract}
We prove Berger's volume conjectures for complete connected Riemannian
manifolds of dimension $n\ge2$ with injectivity radius at least $\pi$.
Balls of radii $\pi/2$ and $\pi$ have at least the volumes of the unit
hemisphere and sphere, respectively. Among balls of radius $\pi/2$,
the hemisphere maximizes the volume fraction of every concentric
subball. Equality in any one comparison at one center characterizes
the unit sphere. For global rigidity we show that one round hemisphere determines the entire manifold.
\end{abstract}
\maketitle
\setlength{\parskip}{3.5pt plus .7pt minus .5pt}

\section{Introduction}

Let $(M^n,g)$ be a complete connected Riemannian manifold without
boundary, $n\ge2$, and let $I=\inj(M)=\inf_{x\in M}\inj_x M$.
Let $\Sph^n$ be the unit round sphere with north pole $N$ and
volume $\alpha_n=\vol\Sph^n$.

We recall Berger's conjecture \cite[Conjecture~6.1]{CK}.

\begin{conjecture}
Let $p\in M$.
\begin{enumerate}
\item[\textup{(a)}] If $0<r\le I/2$, then
\[
 \vol\overline B(p,r)\ge
 \frac{\alpha_n}{2}\left(\frac{2r}{\pi}\right)^n,
\]
with equality only if $\overline B(p,r)$ is isometric to a closed
hemisphere of the round sphere of radius $2r/\pi$.
\item[\textup{(b)}] If $0<r\le I$, then
\[
 \vol\overline B(p,r)\ge \alpha_n\left(\frac{r}{\pi}\right)^n,
\]
with equality if and only if $M$ is isometric to the round sphere
of radius $r/\pi$.
\end{enumerate}
\end{conjecture}

For closed manifolds, Berger's isoembolic inequality \cite{B80}
gives $\vol M\ge\alpha_n(I/\pi)^n$, and Croke \cite{C84} proved
\textup{(b)} after averaging over the center. For a prescribed
center, Berger \cite{B77} in dimension three and Croke
\cite[Proposition~14]{C80} in all dimensions obtained lower bounds
with smaller constants. Croke \cite{C83} proved the bound in
\textup{(a)} for $n\ge3$ when the metric in polar coordinates
about $p$ has the form
$\mathrm ds^2+F(s,\theta)^2g_{\Sph^{n-1}}$.

On surfaces, \textup{(a)} reads $\operatorname{Area}B(p,r)\ge
8r^2/\pi$. Croke \cite[Corollary~1.2]{C09} obtained the lower
bound $(8-\pi)r^2/2$. Chambers, Croke, Liokumovich and Wen
\cite[Theorem~1.3 of the preprint]{CCLW} proved the sharp bound
when $2r$ is at most the convexity radius of $M$. For reversible
Finsler disks of radius $r$ with minimizing interior geodesics,
Cossarini and Sabourau \cite{CS} proved the sharp lower bound
$6r^2/\pi$ for the Holmes--Thompson area.

The equality case in \textup{(a)} leads to a related extension
problem. Connell, Islam, Nguyen and Spatzier \cite[Theorem~3.1]{CINS}
proved that for $\pi/2<r<\pi$ any isometric embedding of
$B_{\Sph^n}(N,r)$ into a complete simply connected Riemannian
$\mathrm{CAT}(1)$ manifold of dimension $n$ extends to an isometry
from $\Sph^n$ onto that manifold. They also ask whether a metric on
$\Sph^n$ with $0\le\operatorname{sec}\le1$ must be round if it agrees with the
round metric on a closed hemisphere \cite[after Theorem~1.1]{CINS}.

In this paper, we prove both parts of Berger's conjecture and strengthen the
equality statement in \textup{(a)}. We state our results at the
scale $\inj(M)\ge\pi$ and denote the open unit hemisphere by
$\Sph^n_+=B_{\Sph^n}(N,\pi/2)$.

\begin{mainthm}\label{two}
If $\inj(M)\ge\pi$, then for every $p\in M$,
\[
 \vol B(p,\pi/2)\ \ge\ \vol \Sph^n_+,\qquad
 \vol B(p,\pi)\ \ge\ \vol \Sph^n .
\]
Equality in either bound at one center holds if and only if $M$ is
isometric to $\Sph^n$.
\end{mainthm}

We also obtain a relative volume comparison for concentric balls.

\begin{mainthm}\label{relative}
If $\inj(M)\ge\pi$, then for every $p\in M$ and every $0<t<\pi/2$,
\begin{equation}\label{mainratio}
 \frac{\vol B(p,t)}{\vol B(p,\pi/2)}
 \ \le\
 \frac{\vol B_{\Sph^n}(N,t)}{\vol \Sph^n_+}.
\end{equation}
Equality for one center and one such $t$ holds if and only if
$M$ is isometric to $\Sph^n$.
\end{mainthm}

Moreover, the following extension theorem requires no curvature bound.

\begin{mainthm}\label{extension}
Suppose $\inj(M)\ge\pi$. If the closed unit hemisphere
$\overline{\Sph^n_+}$ admits a smooth embedding into $M$ preserving
the Riemannian metric, then $M$ is isometric to $\Sph^n$.
\end{mainthm}

To recover \textup{(a)} and \textup{(b)}, apply the first and second
inequalities of Theorem~\ref{two} to $\lambda^2g$ with
$\lambda=\pi/(2r)$ and $\lambda=\pi/r$, respectively. In each case
$\lambda I\ge\pi$, and the volume of the ball of radius $\lambda r$
in the rescaled metric is $\lambda^n\vol B(p,r)$. Thus equality in
\textup{(a)} already forces $M$ to be the round sphere of radius
$2r/\pi$, while equality in \textup{(b)} gives the sphere of radius
$r/\pi$.

In Section~\ref{sec:chord} we use geodesic chords to prove a local
volume comparison and characterize equality. In Section~\ref{sec:ext}
we prove Theorem~\ref{extension} and complete the proofs of
Theorems~\ref{two} and~\ref{relative}.

\section{Volume comparison and rigidity by geodesic chords}\label{sec:chord}

A \emph{chord} of an open set $\Omega\subset M$ is the restriction
of a complete unit-speed geodesic $\gamma$ to a connected component
of $\gamma^{-1}(\Omega)$. Its length is the length of this time
interval. In particular, a tangential contact with $\partial\Omega$
separates two chords.

\begin{prop}\label{thm:ball}
Let $0<R<\infty$. Suppose that every chord of $B(p,R)$ has length
at most $2R$. Then
\begin{equation}\label{ratio}
 \frac{\vol B(p,t)}{\vol B(p,R)}
 \le \frac{\displaystyle\int_0^{\pi t/(2R)}\sin^{n-1}s\dd s}
          {\displaystyle\int_0^{\pi/2}\sin^{n-1}s\dd s}
 \qquad(0<t<R)
\end{equation}
and
\begin{equation}\label{berger}
 \vol B(p,R)\ge \frac{\alpha_n}{2}\left(\frac{2R}{\pi}\right)^n .
\end{equation}
Equality in \eqref{berger}, or in \eqref{ratio} for a single $t$,
holds if and only if $B(p,R)$ with its intrinsic distance is
isometric to an open hemisphere of the round sphere of radius $2R/\pi$.
\end{prop}

\begin{remark}
The chord hypothesis holds whenever $2R\le I$. 
The converse fails even in the equality case. In the unit
$\mathbb{RP}^n$, the open ball of radius $\pi/2$ is a round
hemisphere and all its chords have length $\pi$, although $I=\pi/2$.
This example also explains the use of the intrinsic distance.
Two points at distance $s\in(\pi/4,\pi/2)$ from the center on
opposite radii have intrinsic distance $2s$ and ambient distance
$\pi-2s$.


\end{remark}

For the rest of this section we assume the hypotheses of
Proposition~\ref{thm:ball}. Rescaling the whole manifold by $\pi/(2R)$, we may
take $R=\pi/2$. Write $\rho(x)=d(p,x)$. We shall express the difference
between the two sides of \eqref{ratio} as an integral of nonnegative
errors along chords (Proposition~\ref{exchange}). When these errors
vanish, they determine the Hessian of $\cos\rho$ on a collar
(Lemma~\ref{collar}).

\begin{lemma}\label{radial}
Every geodesic issuing from $p$ minimizes up to distance $\pi/2$.
In particular, $\inj_p M\ge\pi/2$ and $\rho$ is smooth
with $|\nabla\rho|=1$ on $B(p,\pi/2)\setminus\{p\}$.
\end{lemma}

\begin{proof}
For a unit-speed geodesic $\gamma$ through $p$ at time zero,
the interval $(-\pi/2,\pi/2)$ lies in $\gamma^{-1}(B(p,\pi/2))$. Its length
is already $\pi$, so it is the entire component containing zero.
Both endpoints therefore lie at distance $\pi/2$ from $p$.
\end{proof}

\begin{definition}
Let $\Omega\subset M$ be an open and bounded set so that all of whose chords have finite
length. Write $S\Omega$ for its unit tangent bundle and $\Phi_t$ for
the geodesic flow on $SM$. For $v\in S\Omega$, let $I(v)$ be the
component of $\{t:\Phi_t v\in S\Omega\}$ containing zero and put
$\ell(v)=|I(v)|$. For a nonnegative function $F$ on $S\Omega$,
its average along the chord through $v$ is
\[
 PF(v)=\frac{1}{\ell(v)}\int_{I(v)}F(\Phi_t v)\dd t .
\]
\end{definition}

\begin{lemma}\label{lem:avg}
The function $PF$ is constant along each chord. In particular,
$P^2=P$. Moreover, $P$ preserves the Liouville integral,
\begin{equation}\label{avg}
 \int_{S\Omega}PF\dd\lambda=\int_{S\Omega}F\dd\lambda ,
\end{equation}
where $d\lambda(v)=\mathrm{dvol}_g(x)\,d\bar\theta_x(v)$ is
Liouville measure with the spherical measure on each $S_xM$
normalized to have mass one.
\end{lemma}

\begin{proof}
On the open set $\mathcal D=\{(v,t)\in S\Omega\times\mathbb R:t\in I(v)\}$,
we have $I(\Phi_t v)=I(v)-t$. Thus $\ell$ and $PF$ are constant
along each chord, and $P(PF)=PF$.
By invariance of Liouville measure,
$(v,t)\mapsto(\Phi_t v,-t)$ is a measure-preserving involution of
$\mathcal D$. Thus
\[
 \int_{S\Omega}PF\dd\lambda
 =\int_{\mathcal D}\frac{F(\Phi_t v)}{\ell(v)}\dd\lambda\dd t
 =\int_{\mathcal D}\frac{F(v)}{\ell(v)}\dd\lambda\dd t
 =\int_{S\Omega}F\dd\lambda .\qedhere
\]
\end{proof}

We now construct a weight that vanishes on a concentric subball
and has average one on \emph{every} chord of the model hemisphere.

\begin{lemma}\label{visit}
For $0<r<1$, $x\in B(p,\pi/2)$ and $v\in S_xM$, define
\begin{equation}\label{weight}
 Q_r(v)=
 \begin{cases}
  0, & \sin\rho(x)\le r,\\[5pt]
  \displaystyle\max\left\{1,\frac{|d\rho_x(v)|}
                  {\sqrt{1-r^2/\sin^2\rho(x)}}\right\},
      & \sin\rho(x)>r .
 \end{cases}
\end{equation}
Then $PQ_r\ge1$ on every chord of $B(p,\pi/2)$. On the unit
hemisphere, with $\rho$ the distance to the pole, $PQ_r=1$ on every chord.
\end{lemma}

\begin{proof}
Parametrize a chord $\gamma$ on $(0,\ell)$ and write
$s(t)=\rho(\gamma(t))$. This function extends to a Lipschitz
function on $[0,\ell]$ with $s(0)=s(\ell)=\pi/2$.
Put $b=\min\sin s$. If $b>r$, then $Q_r\ge1$ along the entire chord.

Suppose $b\le r$ and put $a=\arcsin r$. To estimate the two
passages through the layer $\{s>a\}$, use the primitive
\begin{equation}\label{time}
 F_a(s)=\int_a^s\frac{\mathrm dy}{\sqrt{1-r^2/\sin^2 y}}
       =\arccos\!\left(\frac{\cos s}{\cos a}\right)
       \qquad (a\le s\le\pi/2).
\end{equation}
In particular, $F_a(a)=0$ and $F_a(\pi/2)=\pi/2$.
Let $t_-$ and $t_+$ be the first and last times
at which $s=a$. For $0<u<t_-$ the values of $s$ on $[0,u]$ stay
strictly above $a$. The chain rule and \eqref{time} give
\[
 \int_0^u\frac{|s'|}{\sqrt{1-r^2/\sin^2s}}\dd t
   =\int_0^u |(F_a\circ s)'|\dd t
   \ge \frac{\pi}{2}-F_a(s(u)).
\]
Let $u\uparrow t_-$ and use monotone convergence on the left.
The right hand side tends to $\pi/2$. Reversing the chord gives
the same bound on $(t_+,\ell)$. These two intervals are disjoint
even for a single tangency, when $t_-=t_+$. Since
all other contributions are nonnegative, we obtain
\begin{equation}\label{cross}
 \int_0^\ell Q_r(\dot\gamma)\dd t
 \ \ge\ \int_{\{s>a\}}\frac{|s'|}{\sqrt{1-r^2/\sin^2s}}\dd t
 \ \ge\ \pi\ \ge\ \ell .
\end{equation}

On the unit hemisphere each chord is a great semicircle of length
$\pi$. Its height is $\cos s(t)=\sqrt{1-b^2}\sin t$, so away from
the pole
\[
 |s'|^2=1-\frac{b^2}{\sin^2 s}.
\]
If $b\ge r$, the fraction in \eqref{weight} is at most one on
$\{s>a\}$, which omits at most one point of the chord, thus
$Q_r=1$. If $b<r$, the fraction exceeds one
on $\{s>a\}$ and $s$ is monotone on each of the two passages.
By \eqref{time} each passage contributes exactly $\pi/2$.
\end{proof}

\begin{remark}
On $\Sph^n_+$ consider a great semicircle tangent to the level
$\rho=a$, where $\sin a=r$. Measuring time from the tangency gives
$\cos s(t)=\cos a\cos t$. Thus $F_a(s)$ is the time it takes to
reach the level $\rho=s$, and the denominator in \eqref{weight}
is the radial speed there. On any chord the fraction in
\eqref{weight} therefore equals $|(F_a\circ s)'|$. Each full passage
through the outer layer contributes at least $\pi/2$. Taking the
maximum with $1$ also accounts for chords that miss $\{\rho=a\}$.
\end{remark}

The next identity converts the weighted estimate into a comparison
of ordinary volumes. Its nonnegative remainder will also determine
the equality cases.

\begin{prop}\label{exchange}
For $0<\tau\le1$ let
\[
 X(\tau)=\vol B(p,\arcsin\tau),\qquad
 X_0(\tau)=\vol B_{\Sph^n}(N,\arcsin\tau).
\]
In particular $X(1)=\vol B(p,\pi/2)$ and $X_0(1)=\alpha_n/2$.
For $0<r<1$ put
\[
 D(r)=\int_{S B(p,\pi/2)}(PQ_r-1)\dd\lambda .
\]
Then $0\le D(r)<\infty$, and for $0<\tau<1$ we have
\begin{equation}\label{conv}
 X(1)X_0(\tau)-X_0(1)X(\tau)
 =\int_{(\tau,1]}D(\tau/w)\dd X_0(w).
\end{equation}
Moreover,
\begin{equation}\label{tail}
 \int_0^1 D(r)\frac{\dd r}{r^{n+1}}
 \le\frac{\vol B(p,\pi/2)-\vol\Sph^n_+}{n}.
\end{equation}
\end{prop}

\begin{proof}
By Lemma~\ref{visit}, $D(r)\ge0$. To compute it, average $Q_r$
over $S_xM$. Where $\sin\rho(x)>r$, choose an orthonormal frame
with first vector $\nabla\rho(x)$, so $|d\rho_x(v)|=|v_1|$.
The fiber average is $K(\sin\rho(x)/r)$, where $K(t)=0$ for
$t\le1$ and
\[
 K(t)=\int_{\Sph^{n-1}}\max\left\{1,
       \frac{|v_1|}{\sqrt{1-t^{-2}}}\right\}\dd\bar\theta(v)
       \qquad(t>1).
\]
The same kernel occurs on $\Sph^n_+$, where $PQ_r=1$.
The measures $dX$ and $dX_0$ are the pushforwards of volume under
the sine of the distance to the respective centers. Applying
\eqref{avg} to both balls gives
\begin{equation}\label{kernel}
 \int K(u/r)\dd X(u)=X(1)+D(r),\qquad
 \int K(w/r)\dd X_0(w)=X_0(1).
\end{equation}
By Lemma~\ref{radial}, $dX$ has a smooth density on $(0,1)$.
Since $K(u/r)\le u/\sqrt{u^2-r^2}$ for $u>r$ and $X(1)<\infty$,
the first integral is finite.

To remove the weight, take $r=\tau/u$ in the second identity
of \eqref{kernel} when $u>\tau$. For $u\le\tau$ the integrand
below vanishes. Thus
\begin{equation}\label{cancel}
 \int_{(0,1]} K(uw/\tau)\dd X_0(w)
 =X_0(1)\,\mathbf 1_{\{u>\tau\}}\qquad (0\le u\le1).
\end{equation}
Integrate against $dX(u)$, interchange the integrals by Tonelli's
theorem and use the first identity in \eqref{kernel} to obtain
\begin{align*}
 X_0(1)\big(X(1)-X(\tau)\big)
 &=\iint K(uw/\tau)\dd X_0(w)\dd X(u)\\
 &=\int_{(\tau,1]}\big(X(1)+D(\tau/w)\big)\dd X_0(w).
\end{align*}
Expanding the right hand side gives \eqref{conv}.

In spherical polar coordinates
$dX_0(w)=\vol(\Sph^{n-1})\,w^{n-1}(1-w^2)^{-1/2}\dd w$.
Substituting $r=\tau/w$ in \eqref{conv} gives
\begin{equation}\label{abel}
 \frac{X(1)X_0(\tau)-X_0(1)X(\tau)}
      {\vol(\Sph^{n-1})\,\tau^n}
 =\int_\tau^1 \frac{D(r)}{r^{n+1}\sqrt{1-(\tau/r)^2}}\dd r .
\end{equation}
As $\tau\downarrow0$, the small ball asymptotics
$X(\tau)\sim X_0(\tau)\sim\vol(\Sph^{n-1})\,\tau^n/n$ show that
the left hand side tends to $(X(1)-X_0(1))/n$.
Since $D\ge0$, Fatou's lemma gives \eqref{tail}.
\end{proof}

Equality in either comparison will force $D$ to vanish on an
interval of thresholds. We first determine what this implies for
the metric on the corresponding part of the ball.

\begin{lemma}\label{collar}
Suppose $0\le\tau<1$ and $D=0$ on $(\tau,1)$.
Then $\ell=\pi$ on $S B(p,\pi/2)$ and
\begin{equation}\label{obata}
 \Hess(\cos\rho)=-(\cos\rho)\,g
 \qquad\text{on }\{\sin\rho>\tau\}.
\end{equation}
\end{lemma}

\begin{proof}
Choose a countable dense set $\mathcal R\subset(\tau,1)$ on which
$D$ vanishes. Since $PQ_r-1\ge0$, we have $PQ_r=1$ for all
$r\in\mathcal R$ on a common set of full measure in $S B(p,\pi/2)$.

Fix the chord $\gamma$ through such a vector and put $s=\rho\circ\gamma$,
$b=\min\sin s$. Choose $r\in\mathcal R$ with $r>b$. The first
integral in \eqref{cross} equals $\ell$, so $\ell=\pi$.

To recover the equation of a great semicircle, set $u=\cos s$.
For $r\in\mathcal R$ and $\sin s>r$ we claim that
\[
 \begin{aligned}
 r<b &\quad\Longrightarrow\quad u^2+(u')^2\le 1-r^2,\\
 r>b &\quad\Longrightarrow\quad u^2+(u')^2\ge 1-r^2.
 \end{aligned}
\]
Indeed, if $r<b$, then $Q_r\ge1$ throughout the chord and its
average is one. Thus the fraction in \eqref{weight} is at most one. If $r>b$, equality in the first inequality of
\eqref{cross} forces the fraction to be at least one on $\{\sin s>r\}$. Both conclusions hold pointwise
there by continuity. Squaring and using
$u^2+(u')^2=\cos^2s+\sin^2s\,(s')^2$ gives the claim.

Consider the open set of times for which
\[
 u'\ne0,\qquad u^2+(u')^2<1-\tau^2.
\]
Here $\sin s>\tau$. If $b\le\tau$, letting $r\downarrow\tau$
through $\mathcal R$ in the second implication would give
$u^2+(u')^2\ge1-\tau^2$, a contradiction. Thus $b>\tau$.
Also $\sin s>b$, since $u'$ vanishes wherever $\sin s$ attains
its positive minimum. We can now let $r$ approach $b$ from both
sides through $\mathcal R$, obtaining
\[
 u^2+(u')^2=1-b^2 .
\]
Differentiation gives $u''+u=0$ on this open set.

At a point $x$ with $\sin\rho(x)>\tau$, the two conditions on $u$
and $u'$ select precisely the unit vectors $v\in S_xM$ satisfying
\[
 0<|d\rho_x(v)|<\sqrt{1-\frac{\tau^2}{\sin^2\rho(x)}} .
\]
Thus $\Hess(\cos\rho)(v,v)+\cos\rho(x)=0$ on this open subset of the unit tangent bundle. By continuity and
full support of Liouville measure, it vanishes everywhere there.
Since $n\ge2$, the indicated directions form a nonempty open subset
of each unit sphere in the collar. A quadratic form vanishing on
the cone over such a set vanishes identically, proving \eqref{obata}.
\end{proof}

\begin{proof}[Proof of Proposition~\ref{thm:ball}]
At the normalized scale $R=\pi/2$, take $0<t<\pi/2$ and set
$\tau=\sin t$. By \eqref{conv} and the polar volume formula
on the unit sphere,
\[
 \frac{\vol B(p,t)}{\vol B(p,\pi/2)}
 =\frac{X(\tau)}{X(1)}
 \le\frac{X_0(\tau)}{X_0(1)}
 =\frac{\displaystyle\int_0^t\sin^{n-1}s\dd s}
       {\displaystyle\int_0^{\pi/2}\sin^{n-1}s\dd s}.
\]
This proves \eqref{ratio}. The bound $\vol B(p,\pi/2)\ge\alpha_n/2$
follows from \eqref{tail}, proving \eqref{berger}.

If $\vol B(p,\pi/2)=\alpha_n/2$, then \eqref{tail} gives $D=0$ on $(0,1)$, and we take $\tau=0$.
If we assume only equality in \eqref{ratio} at one $t$, take
$\tau=\sin t$. The left hand side of \eqref{abel} vanishes, so
positivity of the kernel gives $D=0$ on $(\tau,1)$.
In either case Lemma~\ref{collar} gives $\ell=\pi$ and the Hessian identity \eqref{obata}.

Expanding \eqref{obata} on $\{\sin\rho>\tau\}$ gives
\[
 \Hess\rho=\cot\rho\,(g-d\rho\otimes d\rho).
\]
In polar coordinates about $p$ write $g=\mathrm d\rho^2+g_\rho$.
The tangential part of $\Hess\rho$ on each distance sphere is
$\tfrac12\partial_\rho g_\rho$. Hence
\begin{equation}\label{polar}
 \partial_\rho g_\rho=2\cot\rho\,g_\rho,\qquad
 g=\mathrm d\rho^2+\sin^2\rho\,g_*
 \quad(\arcsin\tau<\rho<\pi/2)
\end{equation}
for a fixed metric $g_*$ on the sphere of directions at $p$.

If $\tau=0$, \eqref{polar} holds down to the center. Smoothness in
normal coordinates implies that $\rho^{-2}g_\rho$ tends as
$\rho\downarrow0$ to the standard metric on the tangent unit sphere.
By \eqref{polar} the same limit is $g_*$. Thus the polar metric
is the round one on the entire ball.

If $\tau>0$, \eqref{polar} only gives the metric on a collar.
We use it to construct a smooth boundary and apply Bangert's theorem on
geodesic chords of constant length \cite{Ba}.

Identify $B(p,\pi/2)$ with the open polar disk in $T_pM$ by $\exp_p$.
Adjoin the sphere $\rho=\pi/2$ to this \emph{abstract} disk, without
making any identifications that might occur at the ambient cut
locus. The resulting closed polar disk carries
a smooth metric up to the boundary. Indeed, in the coordinate
$y=\pi/2-\rho$ that metric is
\[
 \mathrm dy^2+\cos^2 y\,g_* \qquad
 (0\le y<\pi/2-\arcsin\tau).
\]
It extends evenly through $y=0$. The double is smooth and the
common boundary is totally geodesic, being the fixed hypersurface
of the reflection.

Consider in the double a geodesic with initial vector based
in the interior of the first copy. Until its first
exit from $B(p,\pi/2)$ it is the polar lift of the corresponding chord.
The forward exit time of that chord is finite
and $\rho$ tends to $\pi/2$ there. The geodesic in the compact double
therefore meets the added boundary at exactly that time. The
intersection is transverse, since a tangent geodesic would remain
in the totally geodesic boundary by uniqueness.

The implicit function theorem gives a nearby intersection time for
nearby initial vectors. It is still the first intersection. In fact,
choose a short time interval about the original hit on which the
signed boundary coordinate has nonzero derivative. The preceding
compact segment stays a positive distance from the boundary, and
both properties persist for nearby vectors. Reversing the vector
gives continuity of the backward exit time as well. Thus $\ell$ is
continuous on $S B(p,\pi/2)$, and Lemma~\ref{collar} and full support give
$\ell=\pi$ everywhere.

Bangert's theorem \cite[Theorem, p.~273]{Ba} applies to a smooth
compact connected Riemannian manifold with boundary when every
nonconstant geodesic segment with endpoints on the boundary and
all intermediate points in the interior has length $\pi$. Each
such segment in the closed polar disk, parametrized by arc length, is the
closure of one of the interior chords just considered. Hence
the disk is isometric to the closed unit hemisphere, and its
interior gives the required isometry.

Conversely, an intrinsic isometry from $B(p,\pi/2)$ onto $\Sph^n_+$
carries $p$ to the pole. Indeed, intrinsic distance from $p$ equals
$\rho$ by radial minimality. Any sequence converging to an added
boundary point in the metric completion satisfies $\rho\to\pi/2$,
since each closed subball $\{\rho\le\pi/2-\varepsilon\}$ is compact
in $B(p,\pi/2)$. The pole is the unique point of the hemisphere at
distance $\pi/2$ from its boundary. Thus the isometry preserves the
concentric balls, giving both equalities. Restoring the original
scale proves the proposition.
\end{proof}

\section{From a hemisphere to a sphere}\label{sec:ext}

The local comparison determines the metric of a ball at equality.
We now ask how its boundary can sit in the ambient manifold. The
starting point is a simple observation. A loop based at $x$ of
length less than $2\pi$ lies entirely in $B(x,\pi)$, since one can
reach each of its points by the shorter of the two arcs. We use a
family of such loops to study the antipode of $x$ on the equator.

\begin{proof}[Proof of Theorem~\ref{extension}]
Let $E$ be the image of the equator of the embedded hemisphere.
It is a totally geodesic unit $\Sph^{n-1}$, and all ambient
sectional curvatures at points of $E$ equal one. Indeed, the metric
on the interior is round and the metric and its derivatives extend
smoothly to the boundary.

Fix $x\in E$ and write $y=-x$ for its antipode in $E$. A great
semicircle from $x$ to $y$ minimizes in $M$ by the injectivity
radius assumption. In particular $d(x,y)=\pi$. We claim that $y$
is an isolated point of the closed set
\[
 A_x=\{q\in M:d(x,q)\ge\pi\}.
\]

Take a unit-speed great circle $\gamma:[0,2\pi]\to E$ based at $x$,
so that $\gamma(\pi)=y$. Choose a parallel orthonormal frame
$E_1,\ldots,E_{n-1}$ of $\dot\gamma^\perp$ in $TM$ along the
parameter interval, with $E_{n-1}$ normal to $E$. Such a choice
is possible because $E$ is totally geodesic.
The fields
\[
 V_i(t)=\sin(t/2)E_i(t),\qquad 1\le i\le n-1,
\]
vanish at both endpoints. For the fixed-endpoint index form we have
\begin{align}
 I(V_i,V_j)
 &=\int_0^{2\pi}\big(\langle D_tV_i,D_tV_j\rangle
    -\langle R(V_i,\dot\gamma)\dot\gamma,V_j\rangle\big)\dd t
       \notag\\
 &=\delta_{ij}\int_0^{2\pi}
       \left(\tfrac14\cos^2(t/2)-\sin^2(t/2)\right)\dd t
   =-\frac{3\pi}{4}\delta_{ij} . \label{index}
\end{align}
Here $R$ is taken with $\langle R(U,T)T,U\rangle$ equal to the
sectional curvature for an orthonormal pair $U,T$.

For $a=(a_1,\ldots,a_{n-1})$ near zero set
\[
 \Gamma_a(t)=\exp_{\gamma(t)}\!\left(\sum_{i=1}^{n-1}a_iV_i(t)\right),
 \qquad
 \mathcal E(a)=\frac12\int_0^{2\pi}|\dot\Gamma_a(t)|^2\dd t .
\]
The variational fields at zero are exactly $V_1,\ldots,V_{n-1}$.
Both endpoints are fixed at $x$. This variation imposes no condition
on the endpoint velocities and uses no periodicity of the frame.
Since $\gamma$ is a geodesic, the first variation vanishes. The
fixed-endpoint second variation formula and \eqref{index} give
\[
 \partial_i\partial_j\mathcal E(0)=I(V_i,V_j),\qquad
 \mathcal E(a)=\pi-\frac{3\pi}{8}|a|^2+o(|a|^2).
\]
By Cauchy--Schwarz, for every sufficiently small $a\ne0$,
\begin{equation}\label{shortloop}
 L(\Gamma_a)^2\le 2\pi\int_0^{2\pi}|\dot\Gamma_a(t)|^2\dd t
     =4\pi\mathcal E(a)<4\pi^2 .
\end{equation}
The strict inequality holds in a punctured parameter ball because
the Hessian is negative definite on the entire parameter space.

At time $\pi$ these variations move $y$ in all directions orthogonal
to $\dot\gamma(\pi)$. Allowing the time to vary supplies the missing
direction. More precisely, consider
\[
 \Psi(a,s)=\Gamma_a(\pi+s),\qquad
 \partial_{a_i}\Psi(0,0)=E_i(\pi),\qquad
 \partial_s\Psi(0,0)=\dot\gamma(\pi).
\]
Thus $d\Psi_{(0,0)}$ is an isomorphism. By the inverse function theorem
a neighborhood of $y$ is parametrized by small $(a,s)$, with $y$
corresponding to $(0,0)$. For $a\ne0$, \eqref{shortloop} gives
$d(x,\Psi(a,s))\le L(\Gamma_a)/2<\pi$. For $a=0$ and $s\ne0$ the
two arcs of the original circle give
$d(x,\Psi(0,s))\le\pi-|s|$. This proves the isolation claim.

Every unit-speed geodesic from $x$ minimizes up to and including time
$\pi$. Thus $\exp_x(\pi S_xM)$ is a connected subset of $A_x$
containing $y$, since $n\ge2$. The singleton $\{y\}$ is both open
and closed in $A_x$, so this image consists of $y$ alone. As $x$
was arbitrary, we have proved
\begin{equation}\label{return}
 \exp_x(\pi v)=-x\qquad(x\in E,\ v\in S_xM).
\end{equation}

We next show that the geodesics crossing $E$ account for the entire
volume of $M$. No geodesic from $x\in E$ minimizes beyond time $\pi$.
Otherwise \eqref{return} would allow us to replace its initial
segment by a different minimizing segment to $-x$, producing a
minimizing path with a corner. Completeness gives $M=\overline{B(x,\pi)}$,
so $M$ is compact. Any point at distance $\pi$ from $x$ must be
the endpoint of a minimizing segment, hence must be $-x$ by
\eqref{return}. In particular each point off $E$ is at distance
strictly less than $\pi$ from $x$.

For $p\notin E$ consider the set
\[
 U_p=\{v\in S_pM:\exp_p(tv)\in E\text{ for some }t\in[0,\pi]\}.
\]
It is nonempty by a minimizing segment to $x$, and closed by
compactness of the time interval. A hit at time $\pi$ would put $p$
in $E$ by \eqref{return} applied backwards. All hits are transverse
by total geodesy. The implicit function theorem therefore makes
$U_p$ open, so $U_p=S_pM$ by connectedness. This applies to both
time directions.

A geodesic crossing $E$ returns after time $\pi$ by \eqref{return}.
It cannot return sooner. At an earlier return the crossing points
would be at ambient distance less than $\pi$, so they could not be
antipodal in $E$. The shorter great arc in $E$ would then be a
second minimizing segment, contradicting uniqueness below $\pi$.
Thus every chord of $M\setminus E$ has length $\pi$.

Let $\mathcal T$ consist of the transverse unit vectors based on
$E$, with both signs of the normal component allowed. The geodesic
flow defines a diffeomorphism
\[
 \mathcal T\times(0,\pi)\longrightarrow S(M\setminus E),
 \qquad(v,t)\longmapsto\Phi_t v .
\]
Its inverse is determined by the unique preceding crossing, which
depends smoothly on the marked vector by transversality.
For either local unit normal $\nu$ to $E$, the pullback of the
Liouville density with the normalization of Lemma~\ref{lem:avg} is
\[
 |\langle v,\nu\rangle|\dd A(z)\dd\bar\theta_z(v)\dd t
 \qquad(v\in S_zM,\ z\in E).
\]
Indeed, at time zero the flow vector projects to $v$, so its component
normal to the section contributes $|\langle v,\nu\rangle|$. Flow
invariance gives the same density at all times. The omitted fibers
over $E$ have measure zero. Hence
\begin{equation}\label{flux}
 \vol M=\pi\int_E\int_{S_zM}|\langle v,\nu\rangle|
           \dd\bar\theta_z(v)\dd A(z)=\vol\Sph^n .
\end{equation}
For the last equality, apply the same change of variables on
$\Sph^n$. The inner integral depends only on dimension, and $E$ has
the area of the unit equator. Both signs of the normal component
are needed here. Each marked vector has just one preceding crossing,
regardless of the side from which it arrives.

Finally $B(x,\pi/2)$ and $B(-x,\pi/2)$ are disjoint since
$d(x,-x)=\pi$. The remark following Proposition~\ref{thm:ball}
gives the chord bound for both balls. By \eqref{berger} their
volumes are each at least $\alpha_n/2$, so \eqref{flux} forces
equality in both. The local total-volume case of
Proposition~\ref{thm:ball} identifies them with round hemispheres.
Their union has full volume and is therefore dense in $M$. It follows
by continuity that $M$ has constant sectional curvature one.
Completeness gives a Riemannian covering $\Sph^n\to M$, and
\eqref{flux} shows that it has one sheet.
\end{proof}

\begin{proof}[Proof of Theorems~\ref{two} and~\ref{relative}]
By the injectivity radius bound, $B(p,\pi/2)$ satisfies the hypothesis
of Proposition~\ref{thm:ball}. Its two inequalities are
\eqref{mainratio} and the first bound of Theorem~\ref{two}.
Equality in either gives an isometry $F:\Sph^n_+\to B(p,\pi/2)$ taking $N$ to
$p$. For $v\in T_N\Sph^n$ with $|v|<\pi/2$ we have
\[
 F(\exp_N v)=\exp_p(dF_N v).
\]
Since $\inj_p M\ge\pi$, the right hand side gives a smooth embedding
up to $|v|=\pi/2$, still isometric by continuity. Theorem~\ref{extension}
now identifies $M$ with the unit sphere.

For a unit-speed geodesic $\gamma$ with $\gamma(0)=p$ take
$x_\pm=\gamma(\pm\pi/2)$. We have $d(x_-,x_+)=\pi$. The two open
balls of radius $\pi/2$ about $x_\pm$ are disjoint and contained
in $B(p,\pi)$. Hence
\[
 \vol B(p,\pi)\ge\vol B(x_-,\pi/2)+\vol B(x_+,\pi/2)
       \ge 2\vol\Sph^n_+=\alpha_n .
\]
Equality forces equality for both smaller balls, and either one
suffices. Conversely, all the stated equalities hold on the unit
sphere, where an open ball of radius $\pi$ omits only the antipode.
\end{proof}

\paragraph{\textbf{Acknowledgments.}}
The author thanks Professor Jian Ge for useful discussions. The author is supported by the Open Project Program of the Key Laboratory of Mathematics and Complex System at Beijing Normal University (Grant No.~202501). 

\paragraph{\bf AI assistance declaration:}
The paper presented here grew out of extensive discussions between the author
and AI. The author take full responsibility for the mathematical content.


\clearpage
\begin{thebibliography}{99}
\raggedright
\setlength{\itemsep}{3pt}
\bibitem{Ba} V. Bangert, Manifolds with geodesic chords of constant length,
\emph{Math. Ann.} \textbf{265} (1983), 273--281. \doi{10.1007/BF01456020}.
\bibitem{B77} M. Berger, Volume et rayon d'injectivit\'e dans les vari\'et\'es
riemanniennes de dimension 3, \emph{Osaka J. Math.} \textbf{14} (1977), 191--200.
\doi{10.18910/8696}.
\bibitem{B80} M. Berger, Une borne inf\'erieure pour le volume d'une
vari\'et\'e riemannienne en fonction du rayon d'injectivit\'e,
\emph{Ann. Inst. Fourier (Grenoble)} \textbf{30} (1980), no.~3, 259--265.
\doi{10.5802/aif.802}.
\bibitem{CCLW} G. R. Chambers, C. Croke, Y. Liokumovich and H. Wen,
Area of convex disks, \emph{Proc. Amer. Math. Soc.} \doi{10.1090/proc/14092}.
Preprint \arx{1701.06594}.
\bibitem{CINS} C. Connell, M. Islam, T. Nguyen and R. Spatzier,
Rigidity of compact rank one symmetric spaces,
\emph{Math. Ann.} \textbf{395} (2026), Paper No.~73.
\doi{10.1007/s00208-026-03472-y}.
\bibitem{CS} M. Cossarini and S. Sabourau, Minimal area of Finsler disks
with minimizing geodesics, \emph{J. Eur. Math. Soc.} \textbf{26} (2024),
985--1029. \doi{10.4171/JEMS/1339}.
\bibitem{C80} C. B. Croke, Some isoperimetric inequalities and eigenvalue
estimates, \emph{Ann. Sci. \'Ecole Norm. Sup.} (4) \textbf{13} (1980), 419--435.
\doi{10.24033/asens.1390}.
\bibitem{C83} C. B. Croke, On the volume of metric balls,
\emph{Proc. Amer. Math. Soc.} \textbf{88} (1983), 660--664. \doi{10.1090/S0002-9939-1983-0702295-3}.
\bibitem{C84} C. B. Croke, Curvature free volume estimates,
\emph{Invent. Math.} \textbf{76} (1984), 515--521. \doi{10.1007/BF01388471}.
\bibitem{C09} C. B. Croke, Area of small disks, \emph{Bull. Lond. Math. Soc.}
\textbf{41} (2009), 701--708. \doi{10.1112/blms/bdp044}.
\bibitem{CK} C. B. Croke and M. G. Katz, Universal volume bounds in Riemannian
manifolds, \emph{Surv. Differ. Geom.} \textbf{8} (2003), 109--137. \doi{10.4310/SDG.2003.v8.n1.a4}.
\end{thebibliography}
\end{document}